\documentclass[11pt]{amsart}
\usepackage[T1]{fontenc}
\ifdefined\XeTeXversion
  \catcode"2013=\active
  \protected\def–{\textendash}
\fi
\usepackage{amsmath,amssymb,amsthm,mathtools}
\usepackage[margin=1.15in]{geometry}
\usepackage{tikz}

\usepackage[colorlinks=true,linkcolor=black,citecolor=black,urlcolor=black]{hyperref}
\newtheorem{theorem}{Theorem}[section]
\newtheorem{lemma}[theorem]{Lemma}
\newtheorem{proposition}[theorem]{Proposition}
\newtheorem{corollary}[theorem]{Corollary}
\theoremstyle{remark}
\newtheorem{remark}[theorem]{Remark}
\newtheorem{conjecture}[theorem]{Conjecture}
\newcommand{\dist}{\operatorname{dist}}
\newcommand{\Lip}{\operatorname{Lip}_1}
\newcommand{\ind}{\mathbf{1}}
\newcommand{\degG}{\operatorname{deg}}
\newcommand{\lex}{\prec_{\mathrm{lex}}}
\newcommand{\kLLY}{\kappa_{\mathrm{LLY}}}

\title[Polynomial volume growth under nonnegative curvature]{Bounded-degree graphs with nonnegative Ollivier--Ricci curvature have polynomial volume growth}
\author{Shuliang Bai}
\address{Beijing Institute of Mathematical Sciences and Applications,
Beijing, China}
\email{baishuliang@bimsa.cn}
\author{Haoxuan Cheng}
\address{School of Mathematical Sciences, Fudan University,
Shanghai 200433, China}
\email{hxcheng25@m.fudan.edu.cn}
\author{Bobo Hua}
\address{School of Mathematical Sciences, LMNS, Fudan University,
Shanghai 200433, China}
\email{bobohua@fudan.edu.cn}

\date{}
\begin{document}
\begin{abstract} 

We prove polynomial volume growth for unweighted bounded-degree graphs with nonnegative Lin–Lu–Yau curvature (and hence nonnegative Ollivier–Ricci curvature). More precisely, if the maximum degree is at most $d$, then every ball of radius $r$ contains at most $C_d r^{\lfloor 3d/2\rfloor-2}$ vertices, where $C_d$ depends only on $d$. For bipartite graphs, we obtain the improved bound $C_d r^{\lfloor d/2\rfloor}$, which is sharp. This resolves polynomial growth conjecture proposed by Benson, Ralli, and Tetali \cite{BRT}. 

\end{abstract}
\maketitle


\section{Introduction}

The relation between Ricci curvature and volume growth is a
fundamental topic in Riemannian geometry. The Bishop--Gromov
comparison theorem states that on a complete $n$-dimensional
Riemannian manifold with nonnegative Ricci curvature, the
volume of a geodesic ball of radius $r$ is bounded above by
$\omega_n r^n$, where $\omega_n$ is the volume of the unit
ball in $\mathbb R^n$. It is natural to ask whether an
analogous result holds for graphs.

Ollivier \cite{Ollivier,OllivierSurvey} introduced a notion
of Ricci curvature on metric spaces equipped with Markov
kernels in terms of the Wasserstein distance. Lin, Lu and
Yau \cite{LLY} introduced a limiting version of this curvature
for graphs, now known as Lin--Lu--Yau curvature.
Jost and Liu \cite{JL} obtained local curvature estimates
in terms of vertex degrees and triangles.
Bourne, Cushing, Liu, M\"unch and Peyerimhoff \cite{BCLMP}
studied the dependence of Ollivier--Ricci curvature on the
idleness parameter.
M\"unch and Wojciechowski \cite{MW} established a Laplacian
characterization of the curvature, which is particularly
useful in the study of distance functions and volume growth.

Several geometric and analytic properties of graphs with
nonnegative Ollivier--Ricci curvature have been established. Bauer, Jost and Liu \cite{BJL} obtained estimates for the spectrum of the normalized graph Laplacian using neighborhood graphs.
Jost, M\"unch and Rose \cite{JMR} proved the Liouville property
for bounded-degree graphs.
M\"unch \cite{Munch} established a reverse Poincar\'e
inequality for the heat semigroup and derived several
spectral estimates.
Hua and M\"unch \cite{HMSalami} proved that a connected
unweighted graph with nonnegative curvature has at most
two ends. For graphs of bounded geometry with nonnegative curvature outside a finite set, Hua and M\"unch \cite{HM} proved that the space of bounded harmonic functions is finite dimensional and that there are only finitely many nonparabolic ends.

The transport formulation also leads to approximation results and network algorithms. Van der Hoorn, Lippner, Trugenberger and Krioukov \cite{HLLTK} proved convergence of suitably rescaled Ollivier curvature on random geometric graphs to Riemannian Ricci curvature under appropriate sampling and scale assumptions. Bai, Lin, Lu, Wang and Yau \cite{BLLWY} studied existence and uniqueness for a normalized continuous Ricci flow on weighted graphs, with an exit rule for violations of the distance condition. Ni, Lin, Luo and Gao \cite{NLLG} used discrete Ollivier--Ricci flow for community detection. Nguyen et al. \cite{Nguyen} related the  Ollivier curvature to over-smoothing and over-squashing in graph neural networks and proposed a curvature-based graph rewiring algorithm.

Unlike Riemannian manifolds, graphs have no prescribed
dimension, and even graphs of a bounded degree may have
exponential volume growth. Ollivier \cite[Problem~L]{OllivierSurvey}
asked whether an analogue of the Bishop--Gromov comparison
theorem holds for graphs with nonnegative Ollivier--Ricci
curvature. In particular, it is natural to ask whether
nonnegative Ollivier--Ricci curvature forces polynomial
volume growth, with a growth exponent depending only
on the maximum degree.

The exponential volume growth under curvature condition was proved in Paeng \cite{Paeng} and
 Benson, Ralli and Tetali \cite{BRT}. 
Salez \cite{Salez} proved that  expanders with
nonnegative Ollivier--Ricci curvature do not exist.
Brena, Hutchcroft and M\"unch \cite{BHM} proved polynomial
volume growth for vertex-transitive graphs, with a growth
exponent of order at most $d^3$, and obtained a
quasi-polynomial volume bound in an averaged sense for
finite bounded-degree graphs.
Zhou \cite{Zhou} obtained a uniform subexponential volume
growth estimate for general bounded-degree graphs.

Throughout this paper, $G=(V,E)$ is a connected, simple,
undirected graph of maximum degree at most an integer
$d\ge2$. We write $\dist(\cdot,\cdot)$ for the combinatorial
distance and
\[
    B(o,r)=\{v\in V:\dist(o,v)\le r\}
\]
for the ball of radius $r$ centered at $o\in V$.
The following conjecture was proposed by Benson, Ralli, and Tetali \cite{BRT}; see also Brena, Hutchcroft and M\"unch \cite[Remark~1.4]{BHM}.

\begin{conjecture}[Polynomial growth conjecture]Every bounded-degree graph with
nonnegative Ollivier--Ricci curvature satisfies
\[
    |B(o,r)|\le C_d r^{N_d},
\]
where $C_d$ and $N_d$ depend only on the maximum degree $d$.
\end{conjecture}

We consider graphs with unit edge weights and vertex weights equal to the degrees and corresponding simple random walks.
The Lin--Lu--Yau curvature is defined in this setting; see Section~\ref{sec:prelim} for definitions. In this paper, we prove the polynomial growth conjecture. More precisely, we show that one
can take
\[
    N_d=\left\lfloor\frac{3d}{2}\right\rfloor-2.
\]
For bipartite graphs, we obtain the optimal growth
exponent $\lfloor d/2\rfloor$.

Our main result is the following.

\begin{theorem}\label{thm:main}
Let $G$ be a (finite or infinite) connected simple graph of maximum degree at most $d\ge2$. {Assume that $G$ has nonnegative Lin--Lu--Yau curvature. Then} 
for every vertex $o$ and integer $r\ge1$,
\begin{equation}\label{eq:main}
 |B(o,r)|\le(d+1)\left[1+2^d\binom{3r+b_d-1}{b_d}\right],
\end{equation} where $b_d:=\lfloor 3d/2\rfloor-2.$
If $G$ is bipartite, then
\begin{equation}\label{eq:main-bip}
 |B(o,r)|\le(d+1)\left[1+2^d\binom{3r+m_d-1}{m_d}\right],
\end{equation} where $m_d=\lfloor d/2\rfloor.$
{In particular, $|B(o,r)|\le C_d r^{b_d}$ in general, and $|B(o,r)|\le C_d r^{m_d}$ in the bipartite case, where $C_d$ depends only on $d$.} 
\end{theorem}
\begin{remark}
\begin{enumerate}
   
    \item  For the bipartite case, the volume growth exponent is optimal. In fact, for the standard lattice graph $\mathbb Z^n,$ which has zero Lin--Lu--Yau curvature for each edge, the degree is $2n$ and the volume $|B(o,r)|\asymp r^n, r\geq 1.$ This yields the sharpness.
    
    

     \item The estimates are uniform, i.e. all constants in the theorem are independent of the graph and of the center of the ball. 

     \item {Nonnegative Ollivier--Ricci curvature at any fixed idleness implies nonnegative Lin--Lu--Yau curvature. For the $1/2$-lazy simple random walk, the two nonnegativity conditions are equivalent; see Section~\ref{sec:prelim}.} This yields the consequence for Ollivier--Ricci curvature.
\end{enumerate}

\end{remark}




In the Bakry--\'Emery setting, the analogous volume growth
problem has also received considerable attention.
Blachar, Pajot and Salez \cite{BPS2026} proved volume
doubling for edge-regular graphs satisfying
$\mathrm{CD}(0,\infty)$.
Guo, Huang and Huang \cite{GHH2026} obtained volume
doubling and Poincar\'e inequalities for general
bounded-degree graphs satisfying $\mathrm{CD}(0,\infty)$
with respect to the unnormalized Laplacian.





{Our proof relies on an ordered geodesic tree structure and the associated construction of Lipschitz functions. We construct $1$-Lipschitz test functions adapted to this tree in Lemma~\ref{lem:lip} and use the curvature condition to control branching along canonical geodesics starting at the root; see Proposition~\ref{prop:branch}. The resulting bounds on the sum of child ranks allow us to count vertices in each distance sphere; see Lemma~\ref{lem:last} and Corollary~\ref{cor:intermediate}. Finally, we choose a median to the set of the vertices being counted as a new root, which minimizes the sum of distances to these vertices; see Lemma~\ref{lem:median} for definition. This lemma ensures that by \eqref{eq:average} on average, these vertices have at most half of the root's neighbors as admissible initial directions (see \eqref{eq:adm} for definition). This provides a further improvement of the growth exponent
and leads to the bounds in Theorem~\ref{thm:main}.  For bipartite graphs, the absence of edges connecting vertices within the same distance sphere permits a stronger construction of Lipschitz functions, which in turn yields an improved branching estimate in 
Lemma~\ref{lem:bip-budget}.}

The paper is organized as follows:
{Section~\ref{sec:prelim} recalls the curvature definitions and a Laplacian characterization. In Section~\ref{sec:tree}, we construct the ordered geodesic tree and Lipschitz test functions, derive the branching estimates, and prove the intermediate growth bound in Corollary~\ref{cor:intermediate}. Section~\ref{sec:bip} improves these estimates for bipartite graphs. Section~\ref{sec:median} combines refined initial-direction estimates with a distance median to prove the main theorem. Section~\ref{sec:discussion} gives applications.}

\section{Ollivier Ricci Curvature}\label{sec:prelim}

For a graph $G=(V,E)$ with at least two vertices, we write $x\sim y$ if two vertices $x,y$ are  neighbours, i.e. connecting by an edge, $d_x=\degG(x)$ as the (vertex) degree of $x$. For $h:V\to \mathbb R$, we define the normalized Laplacian associated with  the simple random walk as
\[
 \Delta h(x)=Ph(x)-h(x),\qquad Ph(x)=\frac{1}{d_x}\sum_{z\sim x}h(z).
\] 
For $\alpha\in[0,1)$, the probability measure of the $\alpha$-lazy simple random walk at $x$ is
\[
 \mu_x^\alpha=\alpha\delta_x+\frac{1-\alpha}{d_x}\sum_{z\sim x}\delta_z.
\]
The $1$-Wasserstein distance between finitely supported probability measures is
\[
 W_1(\mu,\nu)=\inf_{\pi\in\Pi(\mu,\nu)}\sum_{u,v\in V}\dist(u,v)\pi(u,v),
\]
where $\Pi(\mu,\nu)$ is the set of couplings. The corresponding edge curvature, called Ollivier-Ricci curvature of idleness $\alpha$ \cite{Ollivier}, is
\[
 \kappa_\alpha(x,y)=1-W_1(\mu_x^\alpha,\mu_y^\alpha),\qquad x\sim y.
\]
The Lin--Lu--Yau curvature is defined as, \cite{LLY}, 
\[
 \kLLY(x,y)=\lim_{\alpha\uparrow1}\frac{\kappa_\alpha(x,y)}{1-\alpha}.
\]
We say that a graph has nonnegative Lin--Lu--Yau curvature if $\kLLY(x,y)\geq 0$ for every $x\sim y.$
{For $\alpha\in[0,1)$, concavity of the idleness function and $\kappa_1(x,y)=0$ give $\kappa_\alpha(x,y)\le(1-\alpha)\kLLY(x,y)$. Moreover, $\kLLY(x,y)=2\kappa_{1/2}(x,y)$ by \cite[Theorem~4.4]{BCLMP}.}

{Let $\Lip(V)$ denote the set of real-valued $1$-Lipschitz functions on $V$, satisfying $|h(u)-h(v)|\le\dist(u,v)$ for all $u,v\in V$. We use the following Laplacian characterization due to M\"unch and Wojciechowski.}
\begin{lemma}[{\cite[Theorem~2.1]{MW}}]\label{lem:comparison}
For any $x\sim y,$
\[{\kLLY(x,y)=\inf_{\substack{h\in \Lip(V),\\ h(y)-h(x)=1}}\bigl(\Delta h(x)-\Delta h(y)\bigr).}\]
In particular, for such $h,$
\begin{equation}\label{eq:comparison}
 \Delta h(x)-\Delta h(y)\ge\kLLY(x,y).
\end{equation}
\end{lemma}


\section{Ordered geodesic trees}\label{sec:tree}

For a fixed root \(o\), {define the distance function to $o$ as $$f(v)=\dist(o,v),\quad v\in V.$$} The distance sphere of radius $t$ is given by
\[
S_t=\{v\in V:f(v)=t\}.
\]
For each \(t\geq 0\), choose an arbitrary total order \(\prec_t\) on \(S_t\).
This induces a total order $(V,\prec),$ 
$$u\prec v \Longleftrightarrow f(u)<f(v),\ \mathrm{or}\ f(u)=f(v)=:t, u\prec_t v.$$

A geodesic is a shortest path for the distance function $\mathrm{dist}(\cdot,\cdot)$. {Let $\chi_o$ be the set of all geodesics starting at $o$.}
The order $(V,\prec)$ induces a lexicographic order $\lex$ on $\chi_o.$
More precisely, two geodesics are compared at the first position at which they differ. If one geodesic is a proper prefix of the other, the shorter one is declared smaller.


{Bounded degree gives only finitely many geodesics from $o$ to each fixed vertex.} For each vertex \(v\), let \(\gamma_v\) be {the lexicographically least geodesic from $o$ to $v$, called the \emph{canonical geodesic} (or canonical path) to $v$}. {Every prefix of $\gamma_v$ is canonical: replacing a prefix by an earlier geodesic would give an earlier geodesic to $v$.} The union of these canonical geodesics forms a rooted spanning tree \(T\). {Lyons and Peres \cite[Section~3.4]{LP} describe an analogous geodesic spanning tree for Cayley graphs, defined using a total order on the generators.}


\subsection*{Left sets}
For $x\in V$, define the \emph{left set} of $x$ by
\begin{equation}\label{eq:left}
 A_x=\{w\in V:\gamma_w\lex\gamma_x,\ \gamma_w\text{ is not a prefix of }\gamma_x\}.
\end{equation}
Equivalently, $A_x$ is the union of the subtrees rooted at earlier siblings of the successive vertices on $\gamma_x$. In particular, $A_o=\varnothing$, and no vertex of $\gamma_x$ belongs to $A_x$.

\begin{lemma}[Outward closure]\label{lem:closure}
If $w\in A_x$ and $w\sim v$ with $f(v)=f(w)+1$, then $v\in A_x$.
\end{lemma}
\begin{proof}
Let $i$ be the first position at which $\gamma_w$ and $\gamma_x$ differ. Both paths contain this position, and the vertex of $\gamma_w$ there precedes the corresponding vertex of $\gamma_x$. The path obtained by appending $v$ to $\gamma_w$ is a shortest path to $v$ because $f(v)=f(w)+1$.

By definition, $\gamma_v$ is lexicographically no larger than this extended path. Since $\gamma_v$ and the extended path have the same length, $\gamma_v$ has a first difference with $\gamma_x$ at a position no later than $i$, with its vertex strictly earlier at that position. Indeed, if it agrees with the extended path through position $i$, the assertion follows at position $i$; otherwise its first earlier difference already makes it smaller. It follows that $\gamma_v\lex\gamma_x$ and $\gamma_v$ is not a prefix of $\gamma_x$. Thus $v\in A_x$.
\end{proof}

\begin{lemma}\label{lem:lip}
For every $x\in V$, the function
\begin{equation}\label{eq:h}
 h_x(v)=f(v)-\ind_{A_x}(v)
\end{equation}
is $1$-Lipschitz. Moreover, if $y$ is a child of $x$ in $T$, then $h_y(y)-h_y(x)=1$.
\end{lemma}
\begin{proof}
For an edge $uv$ with $f(u)=f(v)$, the difference of the values of $h_x$ has absolute value at most one. For an edge with $f(v)=f(u)+1$, outward closure, Lemma~\ref{lem:closure}, gives $\ind_{A_x}(u)\le\ind_{A_x}(v)$, so
\[
 h_x(v)-h_x(u)=1-\ind_{A_x}(v)+\ind_{A_x}(u)\in\{0,1\}.
\]
Every edge falls into one of these cases after possibly reversing its orientation. The edgewise inequality implies the global Lipschitz property by summation along shortest paths. Finally, if $y$ is a child of $x$, both $x$ and $y$ lie on $\gamma_y$, hence neither belongs to $A_y$. The last assertion follows from $f(y)=f(x)+1$.
\end{proof}

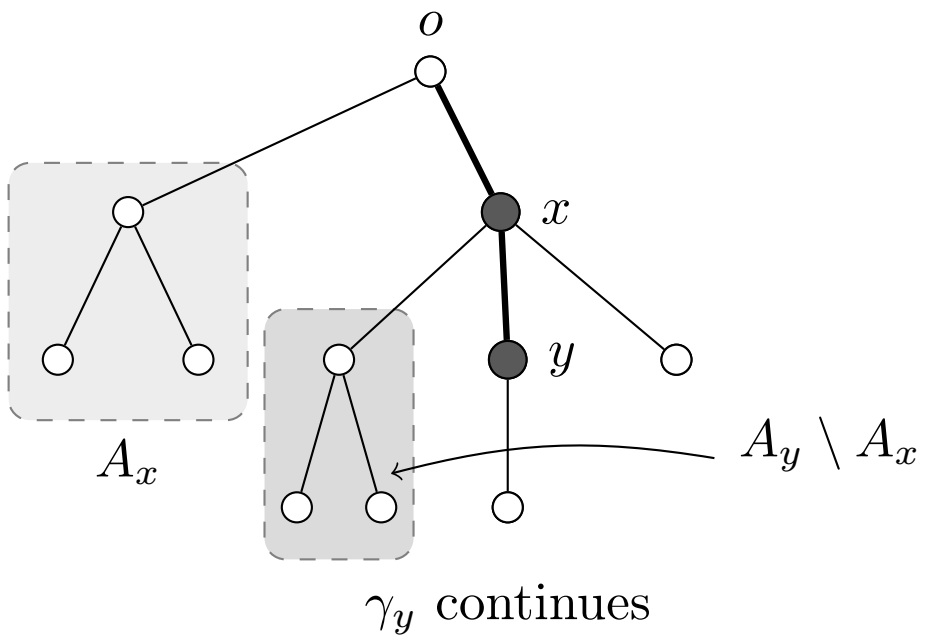
\begin{figure}[ht]
\centering
\begin{tikzpicture}[scale=.93, every node/.style={font=\small},v/.style={circle,draw,fill=white,inner sep=2pt},sel/.style={circle,draw,fill=black!65,text=white,inner sep=2.5pt}]
\node[v,label=above:$o$] (o) at (0,3.2) {};
\node[v] (a) at (-2.15,2.2) {}; \node[sel,label=right:$x$] (x) at (.5,2.2) {};
\node[v] (a1) at (-2.65,1.15) {}; \node[v] (a2) at (-1.65,1.15) {};
\node[v] (b) at (-.65,1.15) {}; \node[sel,label=right:$y$] (y) at (.55,1.15) {}; \node[v] (c) at (1.75,1.15) {};
\node[v] (b1) at (-.95,.1) {}; \node[v] (b2) at (-.35,.1) {}; \node[v] (y1) at (.55,.1) {};
\draw[fill=black!7,draw=black!50,dashed,rounded corners] (-3,2.55) rectangle (-1.3,.72);
\draw[fill=black!14,draw=black!50,dashed,rounded corners] (-1.18,1.51) rectangle (-.12,-.27);
\draw (o)--(a)--(a1) (a)--(a2) (o)--(x)--(b)--(b1) (b)--(b2) (x)--(c) (y)--(y1);
\draw[very thick] (o)--(x)--(y);
\foreach \n in {o,a,a1,a2,b,c,b1,b2,y1}{\node[v] at (\n) {};}
\node[sel] at (x) {}; \node[sel] at (y) {};
\node at (-2.15,.42) {$A_x$}; \node[anchor=west] at (2.05,.55) {$A_y\setminus A_x$};
\draw[->] (2.02,.45) to[bend right=12] (-.28,.34);
\node[below] at (.55,-.3) {$\gamma_y$ continues};
\end{tikzpicture}
\caption{Schematic ordered geodesic tree. The light region represents $A_x$, and the darker region represents the additional left subtree in $A_y$. Here $y$ is the second child of $x$. Non-tree edges are omitted.}
\label{fig:tree}
\end{figure}


For $x\in V$, define the radial drift $q(x):=\Delta f(x)$ and the potential
\begin{equation}\label{eq:F}
 F(x):=P\ind_{A_x}(x)-q(x).
\end{equation}
For a tree edge from a parent $x$ to its child $y$, let $j(x,y)$ be the number of children of $x$ preceding $y$ in the chosen order, called the rank of $y$ (from $x$). Thus the first child has rank zero. {Along a canonical path $x_0,x_1,\ldots,x_t$, write $j_i=j(x_i,x_{i+1})$ for $0\le i<t$.}

\begin{proposition}\label{prop:branch}
For every tree edge from $x$ to $y$,
\begin{equation}\label{eq:branch}
 F(y)-F(x)\ge \kLLY(x,y)+\frac{j(x,y)}{d_x}.
\end{equation}
\end{proposition}
\begin{proof}
By Lemma~\ref{lem:lip}, $h_y=f-\ind_{A_y}$ is an admissible test function in Lemma~\ref{lem:comparison} for the oriented edge $(x,y)$. Neither $x$ nor $y$ belongs to $A_y$, so
\[
 \Delta h_y(x)=q(x)-P\ind_{A_y}(x),\qquad
 \Delta h_y(y)=q(y)-P\ind_{A_y}(y).
\]
Applying Lemma~\ref{lem:comparison} and rearranging gives
\begin{align}
 F(y)-F(x)&\ge \kLLY(x,y)
       +P(\ind_{A_y}-\ind_{A_x})(x).\label{eq:intermediate}
\end{align}

By the prefix property, $A_x\subseteq A_y$. In addition, every child of $x$ preceding $y$ belongs to $A_y\setminus A_x$: its canonical path extends $\gamma_x$ but differs from $\gamma_y$ in the next position, with a strictly earlier vertex. These are $j(x,y)$ distinct neighbors of $x$. Consequently,
\[
 P(\ind_{A_y}-\ind_{A_x})(x)\ge\frac{j(x,y)}{d_x}.
\]
Combining with \eqref{eq:intermediate} proves the claim.
\end{proof}

In particular, {under the nonnegative Lin--Lu--Yau curvature assumption of Theorem~\ref{thm:main}},
\begin{equation}\label{eq:nonneg}
 F(y)-F(x)\ge\frac{j(x,y)}{d_x}\ge\frac{j(x,y)}d.
\end{equation}
The estimate controls the sum of the ranks rather than just the number of branching vertices. This distinction is useful for counting the possible canonical geodesics.

\subsection*{An exact formula and an improved branching budget}
For a vertex $x$, let $c(x)$ be its number of children in $T$. Let $p(x),s(x),u(x)$ count the neighbors of $x$ at distances $f(x)-1,f(x),f(x)+1$ from the root, respectively. Write
\[
 s_-(x)=|\{z\sim x:f(z)=f(x),\ z\in A_x\}|.
\]
These definitions apply at the root as well, with $p(o)=s(o)=0$ and $c(o)=u(o)=d_o$.

\begin{lemma}\label{lem:exact}
For every vertex $x$,
\begin{equation}\label{eq:exact}
 F(x)=\frac{p(x)-c(x)+s_-(x)}{d_x}.
\end{equation}
Consequently, $F(o)=-1$, and for $x\ne o$,
\begin{equation}\label{eq:range}
 -1+\frac{2}{d_x}\le F(x)\le1-\frac{2c(x)}{d_x}.
\end{equation}
The upper bound also holds at the root.
\end{lemma}
\begin{proof}
No inward neighbor of $x$ belongs to $A_x$, since otherwise outward closure, Lemma~\ref{lem:closure}, would imply $x\in A_x$. A tree child of $x$ does not belong to $A_x$ because its canonical path extends $\gamma_x$.

Conversely, let $z$ be an outward neighbor which is not a child of $x$. Appending $z$ to $\gamma_x$ gives a shortest path to $z$, but this path is not canonical. The canonical path $\gamma_z$ is therefore strictly earlier. Since the two paths end at the same vertex, their first difference occurs at a position at most $f(x)$. At this position $\gamma_z$ precedes $\gamma_x$. Thus $z\in A_x$. It follows that
\[
 P\ind_{A_x}(x)=\frac{u(x)-c(x)+s_-(x)}{d_x}.
\]
Subtracting $\Delta f(x)=(u(x)-p(x))/d_x$ gives \eqref{eq:exact}. At a non-root vertex $p(x)\ge1$ and $c(x)\le d_x-p(x)$, which imply the lower bound in \eqref{eq:range}. For the upper bound, observe that $p(x)+c(x)+s_-(x)\le d_x$. The root identity follows directly.
\end{proof}

The upper bound in \eqref{eq:range} is particularly useful at a vertex where a non-first child is chosen. Instead of summing the branching inequality all the way to the endpoint, we stop at the last such choice.

\begin{lemma}\label{lem:last}
{Assume that $G$ has nonnegative Lin--Lu--Yau curvature.} Let $o=x_0,x_1,\ldots,x_t$ be a canonical geodesic, $t\ge1$, and set $j_i=j(x_i,x_{i+1})$. If $F(x_1)\ge a$, then either all ranks $j_1,\ldots,j_{t-1}$ are zero, or
\begin{equation}\label{eq:last}
 \sum_{i=1}^{t-1}j_i\le d(1-a)-3.
\end{equation}
\end{lemma}
\begin{proof}
If some $j_i>0$ for $1\le i\le t-1$, let $k$ be the largest such index. By \eqref{eq:nonneg} and \eqref{eq:range},
\begin{align*}
 \sum_{i=1}^{k-1}j_i
 &\le d\bigl(F(x_k)-F(x_1)\bigr)\\
 &\le d(1-a)-2c(x_k),
\end{align*}
where $d_{x_k}\le d$ was used. Since $c(x_k)\ge j_k+1$ and $j_k\ge1$,
\[
 \sum_{i=1}^{t-1}j_i
 \le d(1-a)-2c(x_k)+j_k
 \le d(1-a)-3.
\]
This proves the assertion, including the case $k=1$ where the preceding sum is empty.
\end{proof}

\begin{corollary}\label{cor:intermediate}
Under the hypotheses of Theorem~\ref{thm:main}, if $d\ge3$, then for every integer $r\ge1$,
\begin{equation}\label{eq:intermediate-growth}
 |B(o,r)|\le1+d\binom{r+2d-5}{2d-4}.
\end{equation}
\end{corollary}
\begin{remark}
    This proves polynomial volume growth 
    $|B(o,r)|\leq Cr^{2d-4}.$ The exponent $2d-4$ needs to be improved later.
\end{remark}
\begin{proof}
By Lemma~\ref{lem:exact}, $F(x_1)\ge-1+2/d$. Lemma~\ref{lem:last} gives $\sum_{i=1}^{t-1}j_i\le2d-5$ (also valid if the sum vanishes). 

To count $|S_t|,$ $t\geq 1,$ it suffices to count canonical paths from $o$ to vertices in $S_t$, since each such vertex has a unique canonical path. 
For $v\in S_t,$ the canonical path from $o$ to $v$ determines a sequence of ranks
\[
 (j_0,j_1,\ldots,j_{t-1})\in\mathbb Z_{\ge0}^{t}.
\]
This assignment is injective: starting at $o$, each rank specifies a unique child in the ordered tree, so the entire path and its endpoint are uniquely recoverable from the sequence. Some rank sequences may not correspond to a path; counting them only increases the upper bound. 
There are at most $d$ choices for $j_0$. The number of $(t-1)$-tuples of nonnegative integers with sum at most $2d-5$ is $\binom{t+2d-6}{2d-5}$. 

Summing this upper bound for $|S_t|$ over $t=1,\ldots,r$ proves \eqref{eq:intermediate-growth} by the hockey-stick identity.
\end{proof}

\section{A doubled perturbation on bipartite graphs}\label{sec:bip}

In a bipartite graph, there are no edges joining vertices in the same distance layer. As a result, the indicator perturbation can be doubled.

\begin{lemma}\label{lem:double}
Suppose $G$ is bipartite. For every $x$, the function $h^{(2)}_x=f-2\ind_{A_x}$ is $1$-Lipschitz. If $y$ is a child of $x$ in $T$, then $h^{(2)}_y(y)-h^{(2)}_y(x)=1$.
\end{lemma}
\begin{proof}
Every edge can be oriented as $uv$ with $f(v)=f(u)+1$. By outward closure, Lemma~\ref{lem:closure},
\[
 h^{(2)}_x(v)-h^{(2)}_x(u)=1-2(\ind_{A_x}(v)-\ind_{A_x}(u))\in\{-1,1\}.
\]
The last assertion follows because neither endpoint of a tree edge $xy$ belongs to $A_y$.
\end{proof}

\begin{proposition}\label{prop:bip}
Suppose $G$ is bipartite. For every tree edge from $x$ to $y$,
\begin{equation}\label{eq:bip-curv}
 \frac{c(y)}{d_y}+\frac{j(x,y)}{d_x}
 \le \frac{c(x)}{d_x}-\frac12\kLLY(x,y).
\end{equation}

In particular, under the nonnegative curvature assumption,
\begin{equation}\label{eq:bip-child}
 \frac{c(y)}{d_y}\le \frac{c(x)-j(x,y)}{d_x}.
\end{equation}
\end{proposition}
\begin{proof}
Define $F_2(x):=2P\ind_{A_x}(x)-\Delta f(x)$. By the count in the proof of Lemma~\ref{lem:exact}, and the absence of same-layer edges,
\[
 F_2(x)=\frac{2(u(x)-c(x))-(u(x)-p(x))}{d_x}
       =1-\frac{2c(x)}{d_x}.
\]
Applying Lemma~\ref{lem:comparison} to $h^{(2)}_y$ and using $A_x\subseteq A_y$ gives
\begin{align*}
 F_2(y)-F_2(x)
 &\ge \kLLY(x,y)+2P(\ind_{A_y}-\ind_{A_x})(x)\\
 &\ge \kLLY(x,y)+\frac{2j(x,y)}{d_x}.
\end{align*}
Substituting the exact expression for $F_2$ proves \eqref{eq:bip-curv}.
\end{proof}

For regular bipartite graphs, \eqref{eq:bip-child} simplifies to $c(y)+j(x,y)\le c(x)$. 

\begin{lemma}\label{lem:bip-budget}
{Assume that $G$ is bipartite and has nonnegative Lin--Lu--Yau curvature.} Let $o=x_0,x_1,\ldots,x_t$ be canonical, with $t\ge1$. If $c(x_1)/d_{x_1}\le a$, then either $j_1=\cdots=j_{t-1}=0$, or
\begin{equation}\label{eq:bip-budget}
 \sum_{i=1}^{t-1}j_i\le da-1.
\end{equation}
\end{lemma}
\begin{proof}
If there is a nonzero rank after the first step, let $k$ be its last index. Summing \eqref{eq:bip-child} gives
\begin{align*}
 \sum_{i=1}^{k-1}j_i
 &\le d\left(\frac{c(x_1)}{d_{x_1}}-\frac{c(x_k)}{d_{x_k}}\right)\\
 &\le da-c(x_k).
\end{align*}
Adding $j_k\le c(x_k)-1$ proves \eqref{eq:bip-budget}.
\end{proof}

In particular, {$c(x_1)/d_{x_1}\le1-1/d_{x_1}\le1-1/d$, so we may take $a=1-1/d$ and obtain} $\sum_{i=1}^{t-1}j_i\le d-2$. The same counting argument as in Corollary~\ref{cor:intermediate} yields
\begin{equation}\label{eq:bip-intermediate}
 |B(o,r)|\le1+d\binom{r+d-2}{d-1}.
\end{equation}
In next section, we improve this polynomial growth exponent by adapting the root order to the target vertices and then choosing a suitable root.

\section{Refined estimates and the proof of the main theorem}\label{sec:median}

For vertices $w,v$ with $v\ne w$, define the set of \emph{admissible initial directions} by
\begin{equation}\label{eq:adm}
 D_w(v)=\{z\sim w:\dist(z,v)=\dist(w,v)-1\},
 \qquad q_w(v)=|D_w(v)|.
\end{equation}
Set $D_w(w)=\varnothing$ and $q_w(w)=0$. The set $D_w(v)$ is exactly the set of neighbors of $w$ which occur as the first step of a shortest path to $v$; it is nonempty when $v\ne w$.

\begin{lemma}\label{lem:order}
Assume that $G$ has nonnegative Lin--Lu--Yau curvature.  Fix $w$ and a nonempty set $S\subseteq N(w)$, where $N(w)$ denote its set of neighbors. Choose the vertex order so that all neighbors in $N(w)\setminus S$ precede all neighbors in $S$, and form the ordered geodesic tree rooted at $w$. Let $x_1$ be the first vertex of $S$ in this order. For every $v$ satisfying $D_w(v)=S$, the canonical path to $v$ starts with $wx_1$. Moreover,
\begin{equation}\label{eq:initial-general}
 F(x_1)\ge-\frac{|S|}{d_w}.
\end{equation}
In the bipartite case,
\begin{equation}\label{eq:initial-bip}
 \frac{c(x_1)}{d_{x_1}}\le\frac{|S|}{d_w}.
\end{equation}
\end{lemma}
\begin{proof}

{Here $f(v)=\dist(w,v)$, and the tree and all quantities derived from it use the root $w$ and the chosen order.} {Since $D_w(v)=S$,} the canonical path {starts} with the least element $x_1$ of $S$. {Every neighbor} of $w$ is {a tree child, so $j(w,x_1)=d_w-|S|$}.

Using $F(w)=-1$ in \eqref{eq:nonneg}{, we obtain
\[
 F(x_1)\ge-1+\frac{d_w-|S|}{d_w}=-\frac{|S|}{d_w}.
\]
If $G$ is bipartite, then} $c(w)=d_w$ {and} \eqref{eq:bip-child} gives
\[
 \frac{c(x_1)}{d_{x_1}}
 \le\frac{d_w-j(w,x_1)}{d_w}=\frac{|S|}{d_w}.
\]
This proves the results.
\end{proof}

\begin{proposition}\label{prop:low}
Assume the hypotheses of Theorem~\ref{thm:main}. For every vertex $w$ and integer $R\ge1$, define
\[
 U(w,R)=\{v\in B(w,R):q_w(v)\le\lfloor d_w/2\rfloor\}.
\]
Then
\begin{equation}\label{eq:low-general}
 |U(w,R)|\le1+2^d\binom{R+b_d-1}{b_d}.
\end{equation}
If $G$ is bipartite, then
\begin{equation}\label{eq:low-bip}
 |U(w,R)|\le1+2^d\binom{R+m_d-1}{m_d}.
\end{equation}
\end{proposition}
\begin{proof}
{
Since $q_w(w)=0$, the root $w$ belongs to $U(w,R)$ and accounts for the term $1$ in the claimed bounds. We group the vertices of $U(w,R)\setminus\{w\}$ according to which neighbors of $w$ can be the first step of a shortest path to them. More precisely, for each nonempty $S\subseteq N(w)$ with $|S|\le\lfloor d_w/2\rfloor$, define
\[
 U_S=\{v\in U(w,R)\setminus\{w\}:D_w(v)=S\}.
\]
Thus two vertices belong to the same group exactly when their sets of admissible first steps coincide. The nonempty groups $U_S$ form a disjoint partition of $U(w,R)\setminus\{w\}$.

Fix $S$ such that the group $U_S\ne\varnothing$. Choose the order in Lemma~\ref{lem:order}, placing all neighbors in $N(w)\setminus S$ before those in $S$. Keep the resulting ordered geodesic tree fixed while counting the vertices of $U_S$.

For $v\in U_S$, write its canonical path as $w=x_0,x_1,\ldots,x_t=v$. Every such path has the same first step $x_1$, the least element of $S$ in the chosen order.\par}


In the general case $F(x_1)\ge-1/2$ by \eqref{eq:initial-general}. Lemma~\ref{lem:last} gives
\[
 \sum_{i=1}^{t-1}j_i\le\lfloor3d/2\rfloor-3=b_d-1.
\]
The right-hand side is nonnegative for $d\ge2$, so this also holds if all ranks after the first are zero. In the bipartite case, \eqref{eq:initial-bip} and Lemma~\ref{lem:bip-budget} instead give
\[
 \sum_{i=1}^{t-1}j_i\le\lfloor d/2\rfloor-1=m_d-1,
\]
again including the all-zero case.

For either case, write $b$ for the corresponding exponent ($b_d$ or $m_d$). The fixed first step and the remaining ranks determine at most one vertex at distance $t$. The number of nonnegative $(t-1)$-tuples of sum at most $b-1$ is $\binom{t+b-2}{b-1}$. Hence the number of targets in this part within radius $R$ is at most
\[
 \sum_{t=1}^R\binom{t+b-2}{b-1}=\binom{R+b-1}{b}.
\]
There are at most $2^{d_w}\le2^d$ possible sets $S$, so the claimed bounds follow.
\end{proof}

\begin{remark}
{For a $d$-regular bipartite graph with nonnegative Lin--Lu--Yau curvature, fix $w$ and a nonempty set $S\subseteq N(w)$ of size $k$. The same argument gives, for every integer $R\ge1$,}
\[
 |\{v\in B(w,R):D_w(v)=S\}|\le\binom{R+k-1}{k}.
\]
{Consequently, for each integer $0\le q\le d$, the number of non-root vertices in $B(w,R)$ having at most $q$ admissible initial directions is bounded by} $\sum_{k=1}^q\binom{d}{k}\binom{R+k-1}{k}$. 
\end{remark}

{The following distance-median argument chooses a root at which a definite fraction of the target vertices have at most half of its neighbors as admissible initial directions.}
\begin{lemma}\label{lem:median}
Let $W\subseteq V$ be finite and nonempty, and let $w$ minimize
\[
 M_W(x)=\sum_{v\in W}\dist(x,v)
\]
over all vertices $x$. Such a vertex exists, called a median to $W$. Then
\begin{equation}\label{eq:average}
 \frac{1}{|W|}\sum_{v\in W}q_w(v)\le\frac{d_w}{2}.
\end{equation}
In particular, with $W_0=\{v\in W:q_w(v)\le\lfloor d_w/2\rfloor\}$, one has
\begin{equation}\label{eq:fraction}
 |W_0|\ge\frac{|W|}{d_w+1}\ge\frac{|W|}{d+1}.
\end{equation}
\end{lemma}
\begin{proof}
The distance sum takes nonnegative integer values, so its minimum on the nonempty vertex set is attained. For each neighbor $z\sim w$, the difference $\dist(z,v)-\dist(w,v)$ is in $\{-1,0,1\}$. Let $n_-(z)$ and $n_+(z)$ denote the numbers of $v\in W$ for which the difference is $-1$ and $1$, respectively. By the minimality of $w$,
\[
 0\le M_W(z)-M_W(w)=n_+(z)-n_-(z).
\]
Since $n_+(z)+n_-(z)\le|W|$, we have $n_-(z)\le |W|/2$. Summing over $z\sim w$ and interchanging the two finite sums proves \eqref{eq:average}. 

Let $k=\lfloor d_w/2\rfloor$. Every vertex in $W\setminus W_0$ has at least $k+1$ admissible directions, so
\[
 (k+1)(|W|-|W_0|)\le \frac{d_w}{2}|W|.
\]
Therefore
\[
 |W_0|\ge\frac{2(k+1)-d_w}{2(k+1)}|W|\ge\frac{|W|}{d_w+1}.
\]

This proves the results.
\end{proof}


\begin{proof}[Proof of Theorem~\ref{thm:main}]
It suffices to assume that $G$ has at least two vertices. Fix a ball $W=B(o,r)$ and choose a distance median $w$ of $W$. By minimality,
\[
 M_W(w)\le M_W(o)\le r|W|.
\]
The triangle inequality also gives
\[
 M_W(w)\ge(\dist(o,w)-r)|W|,
\]
Hence $\dist(o,w)\le2r$ and $W\subseteq B(w,3r)$.

Let $W_0$ be the subset in Lemma~\ref{lem:median}. It follows that
\[
 W_0\subseteq U(w,3r),\qquad |W|\le(d+1)|W_0|.
\]
Applying Proposition~\ref{prop:low} with $R=3r$ gives
\[
 |B(o,r)|\le(d+1)\left[1+2^d\binom{3r+b_d-1}{b_d}\right].
\]
If $G$ is bipartite, we instead obtain
\[
 |B(o,r)|\le(d+1)\left[1+2^d\binom{3r+m_d-1}{m_d}\right].
\]
This yields the results.

\end{proof}

\section{Applications}\label{sec:discussion}
{The polynomial volume bound gives the following spectral and group-theoretic consequences.}

\begin{corollary}
    {Let $G$ be a connected graph with at least two vertices, bounded degree and nonnegative Lin--Lu--Yau curvature. Then the bottom of the spectrum of the positive normalized Laplacian $-\Delta$ on $\ell^2(V,\degG)$ is zero.}
\end{corollary}
{For infinite graphs, a positive bottom of the spectrum of $-L$ forces exponential volume growth; see e.g. \cite{Woess}. This is excluded by Theorem~\ref{thm:main}.}


For a finitely generated group $\Gamma$ and a finite symmetric generating set {$S\subseteq\Gamma\setminus\{e\}$, write $(\Gamma,S)$ for the associated Cayley graph}; see e.g. \cite{Woess} for the definition.

\begin{corollary}
Let $\Gamma$ be a finitely generated group and let
$S\subseteq\Gamma\setminus\{e\}$ be a finite symmetric
generating set with $|S|= d$, where $d\ge2$.
If the Cayley graph $(\Gamma,S)$ has nonnegative
Lin--Lu--Yau curvature, then 
$\Gamma$ is virtually Abelian, i.e.
it has a finite-index
subgroup isomorphic to $\mathbb Z^k$, and
\[
    k\le\left\lfloor\frac{3d}{2}\right\rfloor-2.
\]
If $(\Gamma,S)$ is bipartite, then
\[
    k\le\left\lfloor\frac d2\right\rfloor.
\]
\end{corollary}
\begin{remark}
    This result was first proved by \cite{BB2026,BHM}. The exponent $k$ in the theorem is called the Hirsch rank of a virtually Abelian group. Our result improves the Hirsch rank estimate in \cite{BB2026}, which was $k\leq Cd^3.$
\end{remark}
\begin{proof}
Theorem~\ref{thm:main} gives polynomial growth of
$(\Gamma,S)$, so $\Gamma$ is virtually nilpotent by
Gromov's theorem. By \cite[Theorem~1.9]{BB2026},
$\Gamma$ is virtually abelian; see also
\cite[Corollary~1.6]{BHM}.
Hence, $\Gamma$ has a finite-index subgroup isomorphic
to $\mathbb Z^k$ for some $k\ge0$. Consequently,
$(\Gamma,S)$ has volume growth of order $r^k$.
The asserted bounds on $k$ follow from
Theorem~\ref{thm:main}.
\end{proof}


{The following folkure conjecture (volume doubling conjecture) is still open:  every graph with nonnegative Lin--Lu--Yau curvature and bounded degree satisfies}
$$\sup_{x\in V,r\geq 1}\frac{|B(x,2r)|}{|B(x,r)|}<\infty.$$

\par\medskip
\noindent\textbf{Acknowledgements.}
We thank Florentin M\"unch for helpful discussions, who presented an alternative proof of polynomial growth conjecture using nonlinear semigroup method and gradient estimates in Sanya conference ``Geometric and analytic functional inequalities on discrete spaces" on Sep. 14th, 2026.
S. Bai is supported by NSFC grant no.~12301434. B. Hua is supported by NSFC grant no.~12371056. 

\par\medskip
\noindent\textbf{Statement of AI Use.}
ChatGPT (OpenAI) was used under the direction of the authors to assist with exploring relevant research topics, English-language editing, and LaTeX formatting. The authors developed the mathematical ideas and results and take full responsibility for the content of the manuscript.





\raggedbottom
\bibliographystyle{amsplain}
\bibliography{references}

@article{BLLWY,
  author = {Bai, Shuliang and Lin, Yong and Lu, Linyuan and Wang, Zhiyu and Yau, Shing-Tung},
  title = {{Ollivier Ricci-flow on weighted graphs}},
  journal = {Amer. J. Math.},
  volume = {146},
  number = {6},
  pages = {1723--1747},
  publisher = {Project MUSE},
  year = {2024},
  doi = {10.1353/ajm.2024.a944362},
  url = {https://doi.org/10.1353/ajm.2024.a944362},
}

@article{BJL,
  author = {Bauer, Frank and Jost, J{\"u}rgen and Liu, Shiping},
  title = {{Ollivier--Ricci curvature and the spectrum of the normalized graph Laplace operator}},
  journal = {Math. Res. Lett.},
  volume = {19},
  number = {6},
  pages = {1185--1205},
  publisher = {International Press of Boston},
  year = {2012},
  doi = {10.4310/mrl.2012.v19.n6.a2},
  url = {https://doi.org/10.4310/mrl.2012.v19.n6.a2},
}

@article{GHH2026,
  author  = {Guo, Q. and Huang, X. and Huang, Y. C.},
  title   = {Nonnegative Bakry--{\'E}mery Curvature on
             Bounded-Degree Graphs Implies Volume Doubling
             and Poincar{\'e} Inequalities},
  journal = {arXiv preprint arXiv:2607.15522},
  year    = {2026}
}

@article{BRT,
  author = {Benson, Brian and Ralli, Peter and Tetali, Prasad},
  title = {{Volume growth, curvature, and Buser-type inequalities in graphs}},
  journal = {Int. Math. Res. Not. IMRN},
  volume = {2021},
  number = {22},
  pages = {17091--17139},
  publisher = {Oxford University Press (OUP)},
  year = {2021},
  doi = {10.1093/imrn/rnz305},
  url = {https://doi.org/10.1093/imrn/rnz305},
}

@article{BCLMP,
  author = {Bourne, D. P. and Cushing, D. and Liu, S. and M{\"u}nch, F. and Peyerimhoff, N.},
  title = {{Ollivier--Ricci idleness functions of graphs}},
  journal = {SIAM J. Discrete Math.},
  volume = {32},
  number = {2},
  pages = {1408--1424},
  publisher = {Society for Industrial \& Applied Mathematics (SIAM)},
  year = {2018},
  doi = {10.1137/17m1134469},
  url = {https://doi.org/10.1137/17m1134469},
}

@misc{BB2026,
  author = {Brena, Camillo and Bru{\`e}, Elia},
  title = {{Ollivier--Ricci Curvature on Groups of Polynomial Growth}},
  year = {2026},
  url = {https://arxiv.org/abs/2608.14232},
  howpublished = {arXiv:2608.14232},
  eprint = {2608.14232},
  archiveprefix = {arXiv},
  primaryclass = {math.DG},
}

@misc{BHM,
  author = {Brena, Camillo and Hutchcroft, Tom and M{\"u}nch, Florentin},
  title = {{Transitive graphs of non-negative Ollivier-Ricci curvature have polynomial growth}},
  year = {2026},
  url = {https://arxiv.org/abs/2512.03968v2},
  howpublished = {arXiv:2512.03968v2},
  eprint = {2512.03968v2},
  archiveprefix = {arXiv},
  primaryclass = {math.DG},
}

@article{HLLTK,
  author = {van der Hoorn, Pim and Lippner, Gabor and Trugenberger, Carlo and Krioukov, Dmitri},
  title = {{Ollivier curvature of random geometric graphs converges to Ricci curvature of their Riemannian manifolds}},
  journal = {Discrete Comput. Geom.},
  volume = {70},
  number = {3},
  pages = {671--712},
  publisher = {Springer Science and Business Media LLC},
  year = {2023},
  doi = {10.1007/s00454-023-00507-y},
  url = {https://doi.org/10.1007/s00454-023-00507-y},
}

@article{HM,
  author = {Hua, Bobo and M{\"u}nch, Florentin},
  title = {{Graphs with nonnegative curvature outside a finite subset, harmonic functions, and number of ends}},
  journal = {J. Lond. Math. Soc. (2)},
  volume = {110},
  number = {6},
  pages = {e70034},
  eid = {e70034},
  publisher = {Wiley},
  year = {2024},
  doi = {10.1112/jlms.70034},
  url = {https://doi.org/10.1112/jlms.70034},
}

@article{HMSalami,
  author = {Hua, Bobo and M{\"u}nch, Florentin},
  title = {{Every salami has two ends}},
  journal = {J. Reine Angew. Math.},
  volume = {821},
  pages = {291--321},
  publisher = {Walter de Gruyter GmbH},
  year = {2025},
  doi = {10.1515/crelle-2025-0003},
  url = {https://doi.org/10.1515/crelle-2025-0003},
}

@article{JL,
  author = {Jost, J{\"u}rgen and Liu, Shiping},
  title = {{Ollivier's Ricci curvature, local clustering and curvature-dimension inequalities on graphs}},
  journal = {Discrete Comput. Geom.},
  volume = {51},
  number = {2},
  pages = {300--322},
  publisher = {Springer Science and Business Media LLC},
  year = {2014},
  doi = {10.1007/s00454-013-9558-1},
  url = {https://doi.org/10.1007/s00454-013-9558-1},
}

@misc{JMR,
  author = {Jost, J{\"u}rgen and M{\"u}nch, Florentin and Rose, Christian},
  title = {{Liouville property and non-negative Ollivier curvature on graphs}},
  year = {2019},
  url = {https://arxiv.org/abs/1903.10796},
  howpublished = {arXiv:1903.10796},
  eprint = {1903.10796},
  archiveprefix = {arXiv},
  primaryclass = {math.DG},
}

@article{LLY,
  author = {Lin, Yong and Lu, Linyuan and Yau, Shing-Tung},
  title = {{Ricci curvature of graphs}},
  journal = {Tohoku Math. J. (2)},
  volume = {63},
  number = {4},
  pages = {605--627},
  publisher = {Mathematical Institute, Tohoku University},
  year = {2011},
  doi = {10.2748/tmj/1325886283},
  url = {https://doi.org/10.2748/tmj/1325886283},
}

@book{LP,
  author = {Lyons, Russell and Peres, Yuval},
  title = {{Probability on Trees and Networks}},
  series = {Cambridge Series in Statistical and Probabilistic Mathematics},
  volume = {42},
  pages = {xv+699},
  publisher = {Cambridge University Press, New York},
  year = {2016},
  isbn = {978-1-107-16015-6},
  mrclass = {60C05 (05C05 05C81 28A80 60J50 60J80 60K35 82B41)},
  mrnumber = {3616205},
  doi = {10.1017/9781316672815},
  url = {http://dx.doi.org/10.1017/9781316672815},
  note = {Available at \url{https://rdlyons.pages.iu.edu/}},
}

@article{Munch,
  author = {M{\"u}nch, Florentin},
  title = {{Non-negative Ollivier curvature on graphs, reverse Poincar\'e inequality, Buser inequality, Liouville property, Harnack inequality and eigenvalue estimates}},
  journal = {J. Math. Pures Appl. (9)},
  volume = {170},
  pages = {231--257},
  publisher = {Elsevier BV},
  year = {2023},
  doi = {10.1016/j.matpur.2022.12.007},
  url = {https://doi.org/10.1016/j.matpur.2022.12.007},
}

@article{MW,
  author = {M{\"u}nch, Florentin and Wojciechowski, Rados{\l}aw K.},
  title = {{Ollivier Ricci curvature for general graph Laplacians: Heat equation, Laplacian comparison, non-explosion and diameter bounds}},
  journal = {Adv. Math.},
  volume = {356},
  pages = {106759},
  eid = {106759},
  publisher = {Elsevier BV},
  year = {2019},
  doi = {10.1016/j.aim.2019.106759},
  url = {https://doi.org/10.1016/j.aim.2019.106759},
}

@inproceedings{Nguyen,
  author = {Nguyen, Khang and Hieu, Nong Minh and Nguyen, Vinh Duc and Ho, Nhat and Osher, Stanley and Nguyen, Tan Minh},
  title = {{Revisiting over-smoothing and over-squashing using Ollivier--Ricci curvature}},
  booktitle = {Proceedings of the 40th International Conference on Machine Learning},
  editor = {Krause, Andreas and Brunskill, Emma and Cho, Kyunghyun and Engelhardt, Barbara and Sabato, Sivan and Scarlett, Jonathan},
  series = {Proceedings of Machine Learning Research},
  volume = {202},
  pages = {25956--25979},
  publisher = {PMLR},
  year = {2023},
  url = {https://proceedings.mlr.press/v202/nguyen23c.html},
}

@article{NLLG,
  author = {Ni, Chien-Chun and Lin, Yu-Yao and Luo, Feng and Gao, Jie},
  title = {{Community detection on networks with Ricci flow}},
  journal = {Sci. Rep.},
  volume = {9},
  number = {1},
  pages = {9984},
  eid = {9984},
  publisher = {Springer Science and Business Media LLC},
  year = {2019},
  doi = {10.1038/s41598-019-46380-9},
  url = {https://doi.org/10.1038/s41598-019-46380-9},
}

@article{Paeng,
  author = {Paeng, Seong-Hun},
  title = {{Volume and diameter of a graph and Ollivier's Ricci curvature}},
  journal = {European J. Combin.},
  volume = {33},
  number = {8},
  pages = {1808--1819},
  publisher = {Elsevier BV},
  year = {2012},
  doi = {10.1016/j.ejc.2012.03.029},
  url = {https://doi.org/10.1016/j.ejc.2012.03.029},
}

@article{Ollivier,
  author = {Ollivier, Yann},
  title = {{Ricci curvature of Markov chains on metric spaces}},
  journal = {J. Funct. Anal.},
  volume = {256},
  number = {3},
  pages = {810--864},
  publisher = {Elsevier BV},
  year = {2009},
  doi = {10.1016/j.jfa.2008.11.001},
  url = {https://doi.org/10.1016/j.jfa.2008.11.001},
}

@incollection{OllivierSurvey,
  author = {Ollivier, Yann},
  title = {{A survey of Ricci curvature for metric spaces and Markov chains}},
  booktitle = {Probabilistic Approach to Geometry},
  series = {Adv. Stud. Pure Math.},
  volume = {57},
  pages = {343--381},
  publisher = {Math. Soc. Japan},
  address = {Tokyo},
  year = {2010},
  doi = {10.2969/aspm/05710343},
  url = {https://doi.org/10.2969/aspm/05710343},
}

@article{Salez,
  author = {Salez, Justin},
  title = {{Sparse expanders have negative curvature}},
  journal = {Geom. Funct. Anal.},
  volume = {32},
  number = {6},
  pages = {1486--1513},
  publisher = {Springer Science and Business Media LLC},
  year = {2022},
  doi = {10.1007/s00039-022-00618-3},
  url = {https://doi.org/10.1007/s00039-022-00618-3},
}

@book{Woess,
  author = {Woess, Wolfgang},
  title = {{Random Walks on Infinite Graphs and Groups}},
  series = {Cambridge Tracts in Mathematics},
  volume = {138},
  publisher = {Cambridge University Press},
  year = {2000},
  month = feb,
  isbn = {9780511470967},
  doi = {10.1017/CBO9780511470967},
  url = {https://doi.org/10.1017/CBO9780511470967},
}

@misc{Zhou,
  author = {Zhou, Chiyu},
  title = {{Pointwise subexponential growth and near-diffusive displacement on bounded-degree graphs with non-negative Ollivier--Ricci curvature}},
  year = {2026},
  url = {https://arxiv.org/abs/2607.27162},
  howpublished = {arXiv:2607.27162},
  eprint = {2607.27162},
  archiveprefix = {arXiv},
  primaryclass = {math.DG},
}

@misc{BPS2026,
  author = {Blachar, Guy and Pajot, Herv{\'e} and Salez, Justin},
  title = {{Edge-regular graphs with non-negative curvature have polynomial growth}},
  year = {2026},
  url = {https://arxiv.org/abs/2606.11094},
  howpublished = {arXiv:2606.11094},
  eprint = {2606.11094},
  archiveprefix = {arXiv},
  primaryclass = {math.CO},
}
\end{document}